\documentclass[11pt,a4paper]{article}
\usepackage[T1]{fontenc}
\usepackage{lmodern}
\usepackage{amsmath,amssymb,amsthm}
\usepackage[margin=24mm,top=22mm,bottom=22mm]{geometry}
\usepackage{microtype}
\usepackage[hidelinks]{hyperref}
\hypersetup{
  pdftitle={Fourier matrices of square-free order may have singular principal submatrices},
  pdfsubject={A zero principal minor of size 29 in the Fourier matrix of order 210}}
\newcommand{\F}{\mathcal F}
\newcommand{\Z}{\mathbb Z}

\begin{document}
\begin{center}
{\LARGE\bfseries Fourier matrices of square-free order\\[2pt]
may have singular principal submatrices\par}
\vspace{9pt}
{\large Andrei Caragea\textsuperscript{1}\quad
Dae Gwan Lee\textsuperscript{2}\quad
Romanos Diogenes Malikiosis\textsuperscript{3}\quad
G\"otz  Pfander\textsuperscript{1}\par}
\vspace{5pt}
{\small
\textsuperscript{1}Mathematical Institute for Machine Learning and Data Science,\\
Katholische Universit\"at Eichst\"att-Ingolstadt, Germany\\
\textsuperscript{2}Department of Applied Mathematics, Pukyong National University, South Korea\\
\textsuperscript{3}Department of Mathematics, Aristotle University of Thessaloniki, Greece\par}
\end{center}
\begin{quotation}\small
\noindent\textsc{Abstract.}
We construct a singular $29\times 29$ principal submatrix  of the Fourier matrix of order $210=2\cdot3\cdot5\cdot7$ and thereby disprove the conjecture that all principal minors of Fourier matrices of square-free order are nonzero.
\end{quotation}

\noindent
Let $\omega_N=e^{2\pi i/N}$ and let $\F_N=(\omega_N^{k\ell})_{0\le k,\ell<N}$ be the Fourier matrix of order $N$. For $K\subseteq\Z_N$, we denote by $\F_N[K,K]$
the principal submatrix with rows and columns indexed by $K$. 
For $p$ prime, the set of units in $\Z_p$ is denoted by $\Z_p^\ast = \{ 1,2,\ldots,p-1 \}$. 


For $N$ square-free, it was conjectured  that all principal submatrices $\F_N[K,K]$ have nonzero determinant \cite{CMN,CL,CLMP}. The case where $N$ is the product of two distinct primes was studied in~\cite{CL,CLMP,L,EK,GZW}. No zero principal minors exist, for example, for $N=pq$ with $p\in\{2,3,5,7\}$ and $q\neq p$ prime~\cite{CLMP,L}. Gu, Zhou and Wang proved the same for $N=143=11\cdot13$~\cite{GZW}. 
For products of more primes, there are some partial results~\cite{CLMP,GZW,WZ}, for example, when $N=2\cdot3\cdot p$ for primes $p>3$~\cite{CLMP}, or $N=2\cdot5\cdot p$ for primes $p\notin\{2,5,11\}$~\cite{WZ} or when $N=p_1\dotsm p_k$, where each $p_\ell$ is much larger than the product of the preceding primes $p_1\dotsm p_{\ell-1}$ \cite{CLMP}.


We now describe a counterexample for $N=210$ obtained with the help of ChatGPT. 
Note that $210=2\cdot3\cdot5\cdot7$ is the smallest product of four distinct primes; surprisingly, we were not able to locate other products of four primes that lead to counterexamples.  The conjecture remains open in general for products of two or three distinct primes. Our counterexample also disproves Zhou's conjecture~\cite[Conjecture~3]{Zhou}, since extending a nonzero vector in the kernel of a singular principal submatrix by zero yields a vector whose support is disjoint from that of its Fourier transform.



\vspace{.3cm}
Clearly, the finite groups $\Z_{210}$ and  $\Z_2\times\Z_3\times\Z_5\times\Z_7$ are isomorphic. By \cite[Lemma~3.4]{CLMP}, the principal minors of \[
  A:=\F_2\otimes\F_3\otimes\F_5\otimes\F_7
\] are, up to sign, Galois conjugates of the corresponding principal minors of $\F_{210}$. Hence, it is sufficient to find a zero principal minor of $A$. The rows and columns of $A$ are indexed by quadruples $(x_2, x_3, x_5, x_7)$, where $x_p\in\mathbb{Z}_p$, $p\in\{2, 3, 5, 7\}$.

Since $1^2\equiv (-1)^2\equiv 1$, $2^2\equiv (-2)^2\equiv 4$ and $3^2\equiv (-3)^2\equiv 2$ (all congruences modulo $7$) the set of nonzero squares in $\Z_7^\ast$ is $$D=\{1,2,4\}.$$ Set
\[
  a:=\omega_7+\omega_7^2+\omega_7^4. 
\]
Since $\Z_7^*=D\sqcup(-D)$, we have  \[ 1+a+\overline a =\sum_{j=0}^6 \omega_7^j = 0.\] 

Consider the following subsets of  $\Z_2\times\Z_3\times\Z_5\times\Z_7$: 
\begin{align}\label{eq:table}
\begin{matrix}
    B_1&=&\{0\}&\times&\{0\}&\times&\{0\}&\times&\{0\}&,
    \\ B_2&=& \{0\}&\times&\{0\}&\times& \Z_5^\ast&\times& \{0\}&,
    \\B_3&=&\Z_2^*&\times&\{0\}&\times&\Z_5^\ast&\times&D&, 
    \\
 B_4&=&\{0\}&\times& \Z_3^\ast&\times& \{0\}&\times& -D&,\\
 B_5 &=& \Z_2^*&\times&\Z_3^\ast&\times&\{0\}&\times&-D&.
\end{matrix}
\end{align}
%
These subsets are disjoint, so their union $K=\bigcup_{\ell=1}^5 B_\ell$ has size $1+4+12+6+6=29$.
For convenience, we write each set as 
\[B_\ell=B_{\ell,2}\times B_{\ell,3}\times B_{\ell,5} \times B_{\ell,7} ,
\quad \ell = 1, \ldots, 5 . 
\]

We now prove that the kernel of $A[K,K]$ is not trivial. In fact, we will show that there exists a nonzero vector $v$ in the kernel that is constant on each block $B_\ell$, i.e., there are values $c_1,c_2,c_3,c_4,c_5$, not all zero, such that $v(x)=c_\ell$ for each $x\in B_\ell$ and $A[K,K]v=0$. 

Note that for a block-constant vector $v$ and for $s\in B_k$, we have 
\begin{equation}\label{eq:kernel}
\big(A[K,K]v\big)(s) = \sum_{x\in K} A_{s,x} v(x) = \sum_{\ell=1}^5 c_\ell \sum_{x\in B_\ell} A_{s,x}.
\end{equation}

We claim that the inner sum is independent of the choice of $s$ in $B_k$. Indeed, fix $k,\ell\in\{1,2,3,4,5\}$ and $s\in B_k$. Define $\displaystyle M_{s,\ell}:=\sum_{x\in B_\ell} A_{s,x}$. Then 
\[\begin{split}
M_{s,\ell} & = \sum_{x_2\in B_{\ell,2}}\sum_{x_3\in B_{\ell,3}}\sum_{x_5\in B_{\ell,5}}\sum_{x_7\in B_{\ell,7}} \omega_2^{s_2x_2}\omega_3^{s_3x_3}\omega_5^{s_5x_5}\omega_7^{s_7x_7} \\ 
& = \Big(\sum_{x_2\in B_{\ell,2}}\omega_2^{s_2x_2}\Big) \Big(\sum_{x_3\in B_{\ell,3}}\omega_3^{s_3x_3}\Big) \Big(\sum_{x_5\in B_{\ell,5}}\omega_5^{s_5x_5}\Big) \Big(\sum_{x_7\in B_{\ell,7}}\omega_7^{s_7x_7}\Big) \\ 
& = \prod_{p\in\{2,3,5,7\}} M_{s,\ell}^{(p)},
\end{split}\]
where $\displaystyle M_{s,\ell}^{(p)}:=\sum_{x_p\in B_{\ell,p}} \omega_p^{s_px_p}$. The first equality comes from the tensor structure of $A$ and the fact that each $B_\ell$ is the Cartesian product $B_{\ell,2}\times B_{\ell,3}\times B_{\ell,5} \times B_{\ell,7}$. The second equality is just distributivity applied over the Cartesian product structure. 

Looking at the columns in \eqref{eq:table}, we see that if $B_{\ell,p}=\Z_p^*$, then $B_{k,p}$ is either $\{0\}$ or $\Z_p^*$. In the first case, there is only one choice for $s_p$, namely $s_p=0$ and then $M_{s,\ell}^{(p)}=p-1$. In the latter case, any choice of $s_p$ will be a unit, so $M_{s,\ell}^{(p)}=\sum_{y\in\Z_p^*}\omega_p^{y}=-1$, regardless of the actual choice of $s\in B_k$.

If $B_{\ell,p}=\{0\}$, then $M_{s,\ell}^{(p)}=1$ automatically, again independently of the choice of $s\in B_k$.

Finally, if $B_{\ell,7}=\pm D$, then $B_{k,7}$ is either $\{0\}$ or $\pm D$. In the first case, there is only one possibility for $s_7$, namely $s_7=0$ and then $M_{s,\ell}^{(7)}=3$. In the latter case, a direct computation shows that $M_{s,\ell}^{(7)}=a$ if $B_{k,7}=B_{\ell,7}$ and $M_{s,\ell}^{(7)}=\overline a$ if $B_{k,7}=-B_{\ell,7}$. These computations do not depend on the choice of $s\in B_k$.

These cases cover all the possibilities that appear in table \eqref{eq:table} and so we have that each $M_{s,\ell}^{(p)}$ and therefore each $M_{s,\ell}$ is independent of the choice of $s\in B_k$, proving the claim. 
For $s\in B_k$, we henceforth write $M_{k,\ell}:=M_{s,\ell}$ and $M_{k,\ell}^{(p)}:=M_{s,\ell}^{(p)}$.

\vspace{.3cm}

Returning to \eqref{eq:kernel}, we have 
\[\big(A[K,K]v\big)(s) = \sum_{\ell=1}^5 M_{s,\ell}c_\ell = (Mc)_k,\]
where $M:=\big(M_{k,\ell}\big)_{k,\ell=1}^5$ and $c=\begin{pmatrix} c_1 & c_2 & c_3 & c_4 & c_5\end{pmatrix}^T$. So finding a nonzero block-constant vector $v$ in the kernel of $A[K,K]$ is equivalent to finding a nontrivial vector $c$ in the kernel of the $5\times 5$ matrix $M$. 

Using $\overline a=-(1+a)$, a direct computation gives 
\[ M = \begin{pmatrix}
  1& 4&12&6&6\\
  1&-1&-3&6&6\\
  1&-1&a&-2(1+a)&2(1+a)\\
  1& 4&-4(1+a)&-a&-a\\
  1& 4&4(1+a)&-a&a
 \end{pmatrix}.\]
For example, $M_{3,4}=M_{3,4}^{(2)}\cdot M_{3,4}^{(3)}\cdot M_{3,4}^{(5)}\cdot M_{3,4}^{(7)}=1\cdot 2\cdot 1\cdot \overline a =-2(1+a)$.

Take \[c = \begin{pmatrix}18a+30\\-3(a+2)\\a+2\\3(1-a)\\-8\end{pmatrix},\] which is a nonzero vector since $c_5=-8$. Then 
\[Mc = (a^2+a+2)\begin{pmatrix} 0 & 0 & 7 & -1 & 7\end{pmatrix}^T.\]
Direct expansion gives $a^2=a+2\overline a$. Since $\overline a =-1-a$, we get $a^2+a+2=0$ and thus $c$ is in the kernel of $M$. This means that the kernel of $A[K,K]$ is nontrivial and the construction of the counterexample is complete. 

\medskip
\noindent\textbf{Declaration on the use of AI.}
The authors used ChatGPT to develop the counterexample and to edit this note.
\medskip

\begingroup\fontsize{9.5}{11}\selectfont
\renewcommand{\refname}{\normalsize References}
\makeatletter
\renewcommand{\section}{\@startsection{section}{1}{0pt}{1ex}{.55ex}{\normalfont\bfseries}}
\makeatother

\endgroup
\end{document}